\documentclass[onefignum,onetabnum]{siamonline250211}

\usepackage{lipsum}
\usepackage{amsfonts}
\usepackage{graphicx}
\usepackage{epstopdf}
\usepackage{algorithmic}
\ifpdf
  \DeclareGraphicsExtensions{.eps,.pdf,.png,.jpg}
\else
  \DeclareGraphicsExtensions{.eps}
\fi

\usepackage{enumitem}
\setlist[enumerate]{leftmargin=.5in}
\setlist[itemize]{leftmargin=.5in}

\newsiamremark{remark}{Remark}
\newsiamremark{hypothesis}{Hypothesis}
\crefname{hypothesis}{Hypothesis}{Hypotheses}
\newsiamthm{claim}{Claim}
\newsiamremark{fact}{Fact}
\crefname{fact}{Fact}{Facts}

\newtheorem{example}{Example}

\headers{Stability of non-autonomous linear systems with restricted connectivity}{M.A. Belabbas, V. Bivziuk, D. Liberzon, and V. Zharnitsky}

\title{Stability of non-autonomous linear systems with restricted connectivity\thanks{Submitted to the editors DATE.
}}

\author{Mohamed-Ali Belabbas \footnotemark[3] 
\and Vladyslav Bivziuk\thanks{Department of Mathematics, University of Illinois Urbana-Champaign, Urbana, IL 
  (\email{bivziuk2@illinois.edu},  \email{vzh@illinois.edu}).}
\and Daniel Liberzon \thanks{Coordinated Science Laboratory, University of Illinois Urbana-Champaign, Urbana, IL (\email{belabbas@illinois.edu}, \email{liberzon@illinois.edu}, \email{vzh@illinois.edu}).}
\and Vadim Zharnitsky\footnotemark[2] \footnotemark[3]}

\usepackage{amsopn}

\usepackage[utf8]{inputenc}
\usepackage{pgfplots,graphicx,amsmath,soul}
\pgfplotsset{compat=1.18}
\usepackage{dirtytalk}
\usepackage{tikz}
\usetikzlibrary{arrows.meta, positioning}
\ifpdf
\hypersetup{
  pdftitle={Stability of non-autonomous linear systems with restricted connectivity},
  pdfauthor={M.A. Belabbas, V. Bivziuk, D. Liberzon, and V. Zharnitsky}
}
\fi

\begin{document}

\maketitle

\begin{abstract}
Discrete and continuous non-autonomous linear dynamical systems are studied. The coupling between the variables is formulated according to a connectivity graph which models the systems arising in control and communication problems where only certain interactions within the system are permitted. The full set of necessary and sufficient conditions  is obtained for the possibility or the lack thereof  of asymptotic stability.
\end{abstract}



\section{Introduction and motivation}
\subsection{Background}

Dynamical systems on networks have been extensively studied in the last two decades and even earlier, see, for example, a tutorial by Porter and Gleeson \cite{porter2016dynamical}, and an article on modular dynamical systems by DeVille and Lerman \cite{deville2015modular}. Researchers have considered various applications,  such as synchronization of dynamical systems on networks \cite{wu2007synchronization}, dynamics of interconnected systems \cite{antonelli2013interconnected},  critical value connectivity phenomenon for Kuramoto oscillators \cite{kassabov2021sufficiently}, etc.

On the other hand, numerous practical and theoretical challenges in stability of  control and communications can be analyzed  through dynamical systems with restricted connectivity between various subsystems. Some interactions within a system can be forbidden, undesirable, or absent due to a system failure. Examples of such problems appear in information transmission, distributed computation, and the analysis of metabolic networks, see e.g. \cite{May1972,Dahleh2011,Rotkowitz2006, Fax2004, Jadbabaie2003, parigini2024homeostatic, bliman2025feasibility} and references therein. The focus of this approach is often on the minimal requirements of the system architecture which still allows an asymptotic stability of a fixed point.

As an example, one can consider several agents that are required to arrive at some predefined location at the same moment of time.
In the dynamics and control of decentralized systems, it is a common setup that each agent knows the locations of a subset of all agents. Motivations range from inaccuracy or failure of sensors or communication links to security concerns such as minimizing the chance of eavesdropping. Some agents may even lack information about their own precise location. Can they still arrive at the desired meeting point?

In the case of an underlying linear structure, this problem naturally leads to the linear\footnote{Nonlinear systems are also interesting in this context and will be studied elsewhere.} discrete-time system
$$x\rightarrow x + Ax, \,\, {\rm or} \,\, x_{k+1}= x_k + Ax_k$$ where a current state is updated by a linear map,  or continuous linear system $$\dot x = Ax. $$ In both cases the connectivity matrix $A$ is a sparse matrix with fixed zero entries and nonzero entries can take arbitrary values called free variables (see Example \ref{ex1}). We refer to the space of matrices with this structure as SMS (Sparse Matrix Space), see Definition \ref{defSMS}.  Besides the above-mentioned rendezvous problems for agents, such models may also  arise in biology \cite{biologylarge-scalesystems}.

Our work builds on the results by one of the authors \cite{SMS} where a single realization was considered for a given network topology. In this paper, we allow an arbitrary (but finite) number of iterations in the discrete model and we allow  switching (time-dependent) continuous evolution, satisfying the connectivity constraints in both cases.  This is a natural generalization from the modeling point of view, as connectivity topology can stay fixed while the variables may change with each iteration (or vary in time in the continuous case). Somewhat surprisingly, in the switching (time-dependent) case for both discrete and continuous systems, the stability characterization is considerably easier, as our main theorems show.

 The results are conveniently formulated in the language of graph theory employing directed graphs, possibly with self-loops.  See also Appendix~A for a related result from \cite{SMS} and for the relation of discrete and continuous systems for the single realization scenario.

Although stability criteria for linear systems are well known when no connectivity  constraints are present, it is a nontrivial task to apply them when there is  a nontrivial network topology. In fact, when only a fixed realization of the matrix $A$ is allowed, the stability criteria in terms of graph connectivity are not completely known. See \cite{SMS} for some results on necessary and sufficient conditions.

Other works have been done on linear systems with restricted connectivity and variable coefficients. In \cite{GHARESIFARD-bilinear}, a graph-theoretic condition for stability of bilinear sparse matrix systems is given by introducing an extended graph associated with the original system. If an SMS (Sparse Matrix Space) associated with the extended graph is stable, then the original SMS is stabilizable. The proof of the result relies on the averaging theory for bilinear systems and graph theoretic tools such as a matching of a graph and admissible control which is used to form the extended graph.
We believe that our results do not follow directly from  this result and  our conditions are simpler to formulate. It is also  not clear how the definitions of a matching of a graph and extended graph are related to the notion of a strongly connected component which is used in our results.

 The paper has the following structure. We finish this introductory section with the notation and definitions. Next, in Section~2 we consider discrete linear systems with variable matrices and we formulate and prove a theorem on realization of asymptotic stability. In Section~3 we prove a corresponding theorem for continuous switching (or non-autonomous) systems.

  In Appendix~A we discuss the relation between discrete and continuous systems with a single, time-independent matrix, and Appendix~B collects the results on density of trajectories used in Section~3.

\subsection{Notation and basic definitions}

First, we recall the basic definitions of a sparse matrix space (SMS).
Let $n\in \mathbb N$ and $\alpha \subset \lbrace 1, \ldots, n \rbrace \times \lbrace 1,\ldots, n \rbrace$, i.e. $\alpha$ is a subset of ordered pairs of $1, 2, ..., n$.
\begin{definition}
\label{defSMS}
    A sparse matrix space (SMS) $\Sigma_\alpha$ is a vector space of matrices, where elements of matrices indexed by the set $\alpha$ are free (free variables), and other entries are fixed as zeros (zero variables).
\end{definition}
\begin{example}\label{ex1}
    For instance, if $\alpha=\lbrace (1,2),(1,3),(2,1),(2,2),(3,2) \rbrace$, then a matrix from SMS $\Sigma_\alpha$ is given by
\begin{equation}\notag
\label{ex:ma}A = \left[\begin{matrix}
0 & \ast & \ast \\
\ast & \ast & 0  \\
0 & \ast & 0 \\
\end{matrix}\right],
\end{equation}
where the entries denoted by $\ast$ are arbitrary real numbers. It is easy to see that such matrices form an $|\alpha|$-dimensional vector space; in this example, the dimension is $|\alpha|=5$.
\end{example}

  An SMS $\Sigma_\alpha \subset \mathbb R^{n \times n}$ can be represented as a graph which is a convenient way to study linear systems with restricted connectivity \cite{SMS}.
 \begin{definition}
     A graph associated with an SMS $\Sigma_\alpha$ is a directed graph $G=(V,E)$ with $n$ vertices and $\dim \Sigma_\alpha = |\alpha |$ edges, where there is an edge from vertex $v_i$ to a vertex $v_j$ if $(i,j)$ is in $\alpha$.
 \end{definition}
 Obviously, the more zero variables there are in the matrices of an SMS $\Sigma_\alpha$, the fewer edges are present in  the associated graph.
 \begin{example}
     A graph associated with the SMS $\Sigma_\alpha$ from Example \ref{ex1} has three vertices $V=\{v_1,v_2,v_3\}$ and five edges $E=\{(v_1,v_2),(v_1,v_3),(v_2,v_1),(v_2,v_2),(v_3,v_2)\}.$
 \end{example}

 \vspace{2ex}

\begin{center}
\begin{tikzpicture}[
    >=stealth,                
    node distance=2cm,        
    every node/.style={draw, circle, minimum size=18pt},
    every path/.style={->, thick}
]
    \node (A) at (0,0) {1};
    \node (B) at (2,0) {2};
    \node (C) at (1,2) {3};

    \draw (A) -- (B);
    \draw (A) -- (C);
    \draw (B) -- (A);
    \draw (C) -- (B);

    \draw (B) edge[loop right] (B);
\end{tikzpicture}
\end{center}

\vspace{2ex}


A \emph{directed cycle} of length $k\geq 1$ is a closed directed path $v_{i_1}\to v_{i_2}\to\cdots\to v_{i_k}\to v_{i_1}$ with pairwise distinct vertices $v_{i_1},\ldots,v_{i_k}$; a cycle of length one is a self-loop $(i,i)\in\alpha$, and a vertex $v_i$ with $(i,i)\in\alpha$ is called \emph{self-rooted}. Recall that a \emph{strongly connected component} (SCC) of $G$ is a maximal set of vertices any two of which are joined by directed paths in both directions. Every vertex belongs to exactly one SCC, which may consist of that vertex alone. We call an SCC \emph{nontrivial} if it contains a directed cycle, i.e.\ if it has at least two vertices or consists of a single vertex with a self-loop. A vertex belongs to a nontrivial SCC if and only if it lies on a directed cycle. \\


\noindent\emph{Convention.} Throughout the paper, ``SCC'' means ``nontrivial SCC''. In particular, the phrase ``$v$ does not belong to an SCC'' means that $v$ lies on no directed cycle, i.e.\ there is no directed path of positive length from $v$ to itself.

\vspace{2ex}

Now, we consider the stability problem for matrices from SMS where switching or, more generally, time-dependent behavior  is allowed. The network topology is fixed, but as explained above we are allowed to switch between various realizations of matrices from a given $\Sigma_{\alpha}$ or vary in time the non-zero elements of the matrix  in the continuous case $\dot x = A(t)x$.   For the discrete case, we are allowed to iterate the map $x\rightarrow x +Ax $ using any matrices that meet the network topology restrictions, that is, $A\in \Sigma_\alpha$.

\section{Discrete switching systems with restricted connectivity}

Consider the sequence of  maps $x_j \rightarrow x_j + A_j x_j$, where $A_j \in \Sigma_{\alpha}$ is a sparse matrix with some entries set to be zeros according to the connectivity graph. The remaining entries are free variables and can assume arbitrary  values.
The question is: for which network topology does there exist a sequence of matrices $A_j$ so that   all the solutions will arrive at the equilibrium. If the answer is positive, we say that {\bf mortality} occurs. Formally, we define
\begin{definition}
The discrete-time linear switched system associated with an SMS $\Sigma_\alpha$ is given by
\begin{equation}\label{swdis}
      x(j+1)=(I+A_{j+1})x(j),
\end{equation}
where $j\in \mathbb N_0$, and each $A_j\in \Sigma_\alpha$.

We say that mortality is possible in $m$ steps if there exist $A_1,\ldots, A_m \in \Sigma_\alpha$ so that
\[
x(m)= (I+A_m)\cdots (I+A_1)x(0)=0
\]
for all $x(0)$.
\end{definition}

\noindent
\begin{example}

Let
\[
  A = \begin{bmatrix}
  0 & * \\
  * & 0
  \end{bmatrix}.
\]
Then mortality can be achieved in two steps:
\(x \mapsto x + A_1 x\) and \(x \mapsto x + A_2 x\), where
\[
  A_1 = \begin{bmatrix}
  0 & 1 \\
  1 & 0
  \end{bmatrix},
  \quad
  A_2 = \begin{bmatrix}
  0 & -1 \\
  -1 & 0
  \end{bmatrix}.
\]
\end{example}

\begin{example} \label{ex:3by3}
  For $n=3$, with a cyclic graph: $\alpha= \{ (1,2), (2,3), (3,1) \}$, we can choose

\[
  A_1 = \begin{bmatrix}
  0 & -1 & 0 \\
  0 & 0 &  1/2 \\
  2 & 0 & 0
  \end{bmatrix},
  \quad
  A_2 = \begin{bmatrix}
  0 & 2 & 0 \\
  0 & 0 & 1/2 \\
  -1 & 0 & 0
  \end{bmatrix},
  \quad
  A_3 = \begin{bmatrix}
  0 & -1 & 0 \\
  0 & 0 & -1 \\
  -1 & 0 & 0
  \end{bmatrix} .
\]
Then mortality is achieved in 3 steps, i.e.
\[
(I+A_3) (I+A_2) (I+A_1) = 0 .
\]

\end{example}

It is easy to verify that using a single matrix of this form $A\in \Sigma_{\alpha}$, achieving mortality is impossible.

We now prove that for a cyclic graph mortality is always possible to achieve.
We use the notation $E_{i,j}$ to denote a $n\times n$ matrix with a single nonzero element equal to one in the position $(i,j)$. We prove a more general
result which includes mortality result as an easy corollary.

\begin{theorem}\label{n-cycle}
Let $n\ge2$, and let
\[
\mathcal V=\operatorname{span}_{\mathbb R}
\{E_{12},E_{23},\ldots,E_{n-1,n},E_{n1}\}=\Sigma_\alpha, \quad \alpha=\{(1,2),(2,3),\ldots,(n-1,n),(n,1)\} .
\]
Every $n\times n$ matrix is a finite product of factors $I+A$ with $A\in\mathcal V$.
\end{theorem}
\begin{proof}
Let $\mathcal S$ be the multiplicative semigroup generated by these factors.
Let $T_{ij}(a)=I+aE_{ij}$. We will call them the cycle transvections (or simply transvections). By definition,  the cycle transvections $T_{i,i+1}(a)$ and their inverses $T_{i,i+1}(-a)$ belong to $\mathcal S$, where we use cyclic indexing: all subscripts are taken modulo
$n$, with representatives
$1, 2,  ..., n$.

For distinct $i,j,k$ we have a commutator product relation
\[
T_{ij}(a)T_{jk}(b)T_{ij}(-a)T_{jk}(-b)=T_{ik}(ab).
\]
The last formula can be directly verified using that $E_{ij}^2 =0$ when $i\neq j$ and  using  some cancellations. Following simple directed paths around the $n$-cycle therefore produces all transvections $T_{ij}(a)$, $i\ne j$. This step requires $n\geq 3$. For $n=2$ it is not needed, because $T_{12}(a)$ and $T_{21}(a)$ are themselves generators of $\mathcal S$.

We reference the following fact about transvections that is well known in algebra. For any field $F$ and $n\geq 2$, the special linear group $\mathrm{SL}_n(F)$ is generated by the elementary transvections $T_{ij}(a)$, where $a\in F$ and $i\ne j$. See, for example, the graduate text  \emph{Quaternion Algebras} by Voight \cite{VoightTransvections}, Section~28.3.  Thus, $\mathrm{SL}_n(\mathbb R)\subseteq\mathcal S$.

Next we prove that any nonsingular matrix can be obtained this way.
For $d\in\mathbb R$, define
\[
F_d=I+\sum_{i=1}^{n-1}E_{i,i+1}
       +(-1)^{n-1}(d-1)E_{n1}.
\]
The important property of this matrix is that  $\det F_d=d$. If $M$ is invertible and $d=\det M$, then
\[
M=(MF_d^{-1})F_d\in\mathcal S,
\]
since $\det(MF_d^{-1})=1$. Thus $\mathrm{GL}_n(\mathbb R)\subseteq\mathcal S$. \\

Finally we deal with arbitrary  singular matrices.
It is easy to check that the matrix 
\[
F_0=I+\sum_{i=1}^{n-1}E_{i,i+1}
       +(-1)^{n}E_{n1}
\]
has rank $n-1$ as its determinant vanishes and its leading $(n-1)\times(n-1)$ minor equals one.
Hence invertible row and column operations give
\[
PF_0Q=D_{n-1}:=\operatorname{diag}(1,\ldots,1,0),
\qquad P,Q\in \mathrm{GL}_n(\mathbb R).
\]
Thus $D_{n-1}\in\mathcal S$. Conjugation by permutation matrices (which of course belong to $\mathcal S$) gives every diagonal projection with exactly one zero. Products of appropriate subset of the  projections give
\[
D_r=\operatorname{diag}(\underbrace{1,\ldots,1}_{r},
\underbrace{0,\ldots,0}_{n-r})\in\mathcal S,
\qquad 0\le r\le n.
\]
Finally, every rank-$r$ matrix has the form $M=UD_rV$ with $U,V\in \mathrm{GL}_n(\mathbb R)$, so $M\in\mathcal S$.
\end{proof}

\vspace{2ex}

\vspace{2ex}

\begin{corollary}\label{smaller-cycle}
    Let $\beta$ be a cycle of length at most $n$ in a graph $G$, then  for a subsystem associated with an SMS $\Sigma_\beta$, mortality is possible.
\end{corollary}
Corollary \ref{smaller-cycle} follows immediately from Theorem \ref{n-cycle} by restriction to the subgraph on vertices that are contained in $\beta$. For a cycle of length one (a self-loop $(i,i)$), Theorem~\ref{n-cycle} does not apply, but the claim is trivial: one step with $A=-E_{ii}$ suffices.

To prove the main theorem for discrete systems, we introduce  the following definitions to reformulate this corollary in a different way.
\begin{definition}
     A $\beta$-matrix $A_\beta$ corresponding to a cycle $\beta$ is a matrix obtained from $A\in \Sigma_{\alpha}$ (that corresponds to a graph $G$) by setting  to zero the elements in the matrix  $A$ corresponding to the edges that are not in the cycle $\beta$, i.e.
        \[ [A_{\beta}]_{ij}=\begin{cases}
      0 & \text{ if } (i,j) \notin \beta, \\
      a_{ij} & \text{ otherwise}.
   \end{cases}
\]
\end{definition}
\begin{definition}
    A zero  $\beta$-matrix $A^0_{\beta}$ corresponding to a cycle $\beta$ is a diagonal matrix with  diagonal elements for vertices that are not in the cycle $\beta$ set to one and other elements set  to zero, i.e.,
    all non-diagonal elements are zeros and diagonal elements are
    \[ [A^0_{\beta}]_{ii}=\begin{cases}
      0 & \text{ if } i \in V(\beta), \\
      1 & \text{ if } i \notin V(\beta),
   \end{cases}
\]
where we define $V(\beta)$ to be the set of vertices appearing in $\beta$.
\end{definition}

Note that $A^0_{\beta}$ can be obtained as a permissible product of factors $I+A_{\beta}$.

\begin{example} \label{ex:mixed}
Let  $\Sigma_\gamma$ be defined by  $\gamma=\{(1,2), (2,1), (2,3), (2,4), (3,1), (4,3), (5,4)\}$. A matrix $A\in \Sigma_\gamma$ and the graph associated with the SMS $\Sigma_\gamma$ are given by

\vspace{1ex}

    \begin{minipage}{0.45\textwidth}
        \centering
        \[
        A = \begin{pmatrix}
        0 & a_{12} & 0 & 0 & 0 \\
        a_{21} & 0 & a_{23} & a_{24} & 0 \\
        a_{31} & 0 & 0 & 0 & 0 \\
        0 & 0 & a_{43} & 0 & 0 \\
        0 & 0 & 0 & a_{54} & 0
        \end{pmatrix}
        \]
    \end{minipage}
    \hfill
    \begin{minipage}{0.45\textwidth}
        \centering
        \begin{tikzpicture}[
            node distance={1.8cm},
            main/.style = {draw, circle, minimum size=7mm, thick},
            edge/.style = {->, >={Stealth[scale=1.2]}, thick}
        ]
            \node[main] (1) {1};
            \node[main] (2) [right of=1] {2};
            \node[main] (3) [below of=1] {3};
            \node[main] (4) [below of=2] {4};
            \node[main] (5) [right of=4] {5};

            \draw[edge] (1) to [bend left=15] (2);
            \draw[edge] (2) to [bend left=15] (1);
            \draw[edge] (2) -- (3);
            \draw[edge] (2) -- (4);
            \draw[edge] (3) -- (1);
            \draw[edge] (4) -- (3);
            \draw[edge] (5) -- (4);
        \end{tikzpicture}
    \end{minipage}

    \vspace{2ex}

    \noindent where $a_{ij}\in \mathbb{R}, (i,j)\in \gamma$ are free variables.
    This SMS contains a directed cycle $\beta=\{(1,2), (2,3), (3,1)\}$ involving vertices $1, 2$ and $3$. According to our definitions above, we have
    \begin{equation*}
        A_\beta = \begin{pmatrix} 0 & a_{12} & 0 & 0 & 0 \\ 0 & 0 & a_{23} & 0 & 0 \\ a_{31} & 0 & 0 & 0 & 0 \\ 0 & 0 & 0 & 0 & 0 \\ 0 & 0 & 0 & 0 & 0 \end{pmatrix},
        A^0_\beta = \begin{pmatrix} 0 & 0 & 0 & 0 & 0 \\ 0 & 0 & 0 & 0 & 0 \\ 0 & 0 & 0 & 0 & 0 \\ 0 & 0 & 0 & 1 & 0 \\ 0 & 0 & 0 & 0 & 1 \end{pmatrix}.
    \end{equation*}
\end{example}

\begin{remark}\label{beta}
    Taking into account these definitions, Corollary \ref{smaller-cycle} can be reformulated as follows. Let a graph $G$ contain a cycle $\beta$, then we can get a zero $\beta$-matrix $A_{\beta}^0$ by multiplying matrices $I+A_{\beta}$ in a similar fashion to the one indicated in the proof of Theorem~\ref{n-cycle}. In the above Example \ref{ex:mixed}, the matrix $A_{\beta}^0$ is obtained by applying Example \ref{ex:3by3}  (with $n=3$) by using  the three matrices  there as the upper left $3 \times 3$ blocks.
\end{remark}

Now we state and prove the main theorem for the discrete case.
\begin{theorem}\label{thm:discrete}
    
    For the discrete-time switched system \eqref{swdis} associated with $\Sigma_\alpha$, the following are equivalent:
    \begin{itemize}
    \item[(i)] mortality is possible;
    \item[(ii)] there exist $A_1,A_2,\ldots\in\Sigma_\alpha$ such that $x(j)\to 0$ as $j\to\infty$ for every $x(0)$;
    \item[(iii)] every node of the associated graph belongs to a directed cycle.
    \end{itemize}
\end{theorem}
\begin{remark}
 Equivalently, we can formulate the theorem with the assumption that every node belongs to a nontrivial strongly connected component (SCC). This formulation  will be convenient for the subsequent results where we use graph condensation.
\end{remark}

\begin{proof}
    Let $\Sigma_\alpha$ be an SMS such that every node in the corresponding graph belongs to a directed cycle.

     Then the vertex set of $G$ is covered by $m\le n$ directed cycles $\alpha_1,\ldots,\alpha_m$. These cycles may share vertices, and $G$ may contain edges lying on none of them; such edges are simply set to zero. We prove the theorem by applying Corollary \ref{smaller-cycle} to each cycle. Using the definition, we obtain a class of $\alpha_k$-matrices $A_{\alpha_k}$ for each cycle $\alpha_k$, $k=\overline{1,m}$. Applying Corollary \ref{smaller-cycle}, we multiply appropriate factors $I+A_{\alpha_k}$, to obtain  a zero $\alpha_k$-matrix $A^0_{\alpha_k}$. Multiplying the obtained zero $\alpha_k$-matrices $A^0_{\alpha_m}\ldots A^0_{\alpha_k}\ldots A^0_{\alpha_1}$ yields the zero matrix and leads to mortality: these matrices are diagonal, and every vertex lies in some $V(\alpha_k)$, so each diagonal entry of the product vanishes. If $\alpha_k$ is a cycle of length one, i.e.\ a self-loop $(i,i)$, then $A^0_{\alpha_k}=I-E_{ii}$ is obtained in a single step with $A=-E_{ii}\in\Sigma_\alpha$. This proves (iii)$\Rightarrow$(i). The implication (i)$\Rightarrow$(ii) is trivial, since once $x(m)=0$ the state stays zero.

    Next, we prove that if there is a node that does not belong to a directed cycle, then no such product can be the zero matrix.

Let $\Sigma_\alpha$ be an SMS with a vertex that does not belong to a directed cycle. Without loss of generality, let this vertex be $v_1$. Then, all matrices in $\Sigma_\alpha$ have zero at $(1,1)$ entry, and, consequently,  for any $A\in \Sigma_\alpha$, the matrix  $I+A$ has a one at $(1,1)$ entry.
For $A_i\in \Sigma_\alpha$, the product
\[
\prod_{i=1}^{m}(I+A_i)=I+\sum_{i=1}^{m}A_i +\sum A_iA_j+\ldots
\] still has one at the $(1,1)$ entry since none of the terms in the sums  contribute to the $(1,1)$ entry.

This is due to the fact that a product of $k$ adjacency-type matrices encodes paths of length $k$ between vertices. A nonzero $(1,1)$ entry would correspond to a closed walk through vertex $v_1$, which does not exist by assumption.

Thus, for the initial condition $x(0)=(1,0,\ldots,0)$, we will obtain that $x(m)= (1, *,  \cdots, *)$ for all $m$, preventing the mortality. In particular, $x(m)\not\to 0$ for every choice of $A_j\in\Sigma_\alpha$, so (ii) fails. This proves (ii)$\Rightarrow$(iii).
\end{proof}

 \section{Continuous systems with restricted connectivity}
In this section we consider the linear continuous system with restricted connectivity, given by a differential equation in $\mathbb R^n$,
$
\dot x = A(t) x,
$
 where the matrix $A(t)\in \Sigma_{\alpha}$ for each $t\geq 0$.

We recall that a linear non-autonomous differential equation
\begin{equation}\label{systA(t)}
    \dot x = A(t)x,
\end{equation}
with locally integrable $A(t)$,
possesses a fundamental solution matrix which provides the general solution.
In particular, there exists the  fundamental matrix $\Psi(t)$  solving the matrix equation
\begin{equation}
\begin{split}
    \dot \Psi=A(t) \Psi
    \end{split}
\end{equation}
and satisfying the initial condition $\Psi(0)=I$. Then any initial value problem with the initial condition $x(0)=x_0$ has the solution $x(t)=\Psi(t) x_0.$

 As in the previous section, our goal is to determine under which conditions on the network topology, there exists $A(t) \in \Sigma_{\alpha}$, such that  the system \eqref{systA(t)} has an asymptotically stable equilibrium $x=0$, i.e. $x(t) \rightarrow 0\text{ as }t \rightarrow \infty$.

We reformulate the problem in terms of the fundamental matrix  as follows: find such a one-parameter family of admissible matrices $A(t)\in \Sigma_{\alpha}$ that the system
\begin{equation}\label{syst_FundamentalMatrix}
        \dot \Psi=A(t) \Psi,
\end{equation}
has the fundamental matrix $\Psi(t)$ satisfying  $\Psi(0)=I$ and  $||\Psi(T)||<1$ for some $T>0$.

Then, by extending the coefficients periodically, $A(t+T)=A(t), t \geq 0$,  we obtain the desired asymptotic stability of the origin (in fact, exponential stability)  since we will have
\begin{equation}
    x(mT)=(\Psi (T))^m x_0 \rightarrow 0.
\end{equation}

As before, we first consider the canonical case of a cyclic graph. The general case will be deduced from this special case.

Let \[\alpha=\{(1,1),(1,2),(2,3),(3,4),\ldots,(k,k+1),\ldots,(n-1,n),(n,1)\}\] define the free variables.
We will construct $A(t)\in \Sigma_{\alpha}$ to be represented by the matrices $E_{i,j}$, $(i,j)\in\alpha$, of a cycle graph with a self-loop multiplied by time-dependent coefficients (controls)
\begin{equation}\label{CircularGraph}
\begin{split}
    A(t)&=u_0(t) E_{1,1}+\sum_{i=1}^{n-1}u_i(t) E_{i,i+1}+u_n(t) E_{n,1}.
\end{split}
\end{equation}

Then, the system \eqref{syst_FundamentalMatrix} becomes
\begin{equation}\label{systchow}
\begin{gathered}
    \dot \Psi = \left (u_0(t) E_{1,1}+\sum_{i=1}^{n-1}u_i(t) E_{i,i+1}+u_n(t) E_{n,1} \right ) \Psi
    =\\
    \begin{bmatrix}
E_{11} & E_{12} & E_{23} & \cdots & E_{n-1,n} & E_{n1}
\end{bmatrix}\begin{bmatrix}
u_0(t) \\
u_1(t) \\
u_2(t) \\
\vdots \\
u_{n-1}(t)\\
u_n(t)
\end{bmatrix}\Psi \, ,
\end{gathered}
\end{equation}
where we assume that $u_j(t)$ are measurable, locally integrable functions.
Thus, a bilinear control system with no drift term is constructed.

We will use the ideas of control theory to find an appropriate  control strategy of varying $u_i(t)$ so the fundamental matrix is steered towards an asymptotically stable one.  In practical terms, we will show that any matrix with positive determinant, in particular an asymptotically stable one such as $\frac12 I$, can be obtained as $\Psi(T)$ in this manner. Matrices with negative determinant cannot be reached, since by Liouville's formula $\det\Psi(t)=\exp\big(\int_0^t \operatorname{tr}A(s)\,ds\big)>0$. The standard technical tool is the Chow-Rashevsky theorem.

For the reader's convenience, we recall the following version of the Chow-Rashevsky theorem  (Theorems 3.8.1 and 3.8.2 in \cite{IntroMathControl}) that is used in the proof of the main theorem in this section. We write $N$ for the dimension of the state space; below $N=n^2$.
We start with the standard definition for nonlinear vector fields, of which the linear ones form  a rather special case.

\begin{definition}

 Let $f_i\in \mathcal{C}^\infty (\mathbb R^N)$, $i=\overline{1,q}$ be vector fields over $\mathbb R^N$ with the standard Lie bracket operation
\begin{equation*}
    [f, g] = D_x g \cdot f - D_x f \cdot g.
\end{equation*}
The Lie algebra generated by the vector fields $f_i$ is the smallest subspace $\operatorname{Lie}\{f_1,\ldots,f_q\} \subseteq \mathcal{C}^\infty(\mathbb R^N)$ closed under the bracket operation, which contains all these vector fields.

For a given point $x \in \mathbb{R}^N$, we define a vector space
\[
\operatorname{Lie}\{f_1,\ldots,f_q\}(x) = \{f(x)  \mid f \in \operatorname{Lie}\{f_1,\ldots,f_q\}\} \subseteq \mathbb{R}^N.
\]

\end{definition}
\begin{theorem}[Chow-Rashevsky]
For a nonlinear control system on $\mathbb R^N$ with smooth vector fields $f_i(x)$
$$
\dot{x}=\sum_{i=1}^q u_i f_i(x), \quad u(t)=\left(u_1(t), \ldots, u_q(t)\right) \in \mathbf{U},
$$
fix an initial point $\bar x$ and assume that the control set $\mathbf{U} \subseteq \mathbb{R}^q$ contains a neighborhood of the origin. If
\begin{equation}\label{ChowRashevsky_condition}
    \operatorname{Lie}\{f_1,\ldots,f_q\}(x)=\mathbb{R}^N 
\end{equation}
for all $x$ sufficiently close to $\bar{x}$, then for every $\bar{t}>0$ the reachable set $R(\bar{t}, \bar{x})$ is a neighborhood of $\bar{x}$. Moreover, if the condition \eqref{ChowRashevsky_condition} holds for all $x\in \mathbb R^N$, then global controllability is established
$$
R(\bar{x})=\mathbb R^N.
$$
\end{theorem}

\begin{remark}\label{rem:ChowManifold}
The theorem holds, with the same proof, for a driftless system on a connected smooth manifold $M$ of dimension $N$: if \eqref{ChowRashevsky_condition} holds at every $x\in M$ (with $\mathbb R^N$ replaced by $T_xM$), then every point of $M$ can be reached from every other point by trajectories that stay in $M$; see, e.g., \cite[Thm.~5.9]{LieBrackets}. 
We need this version because our state space is $\mathrm{GL}(n)$ or an open connected subset of it, rather than $\mathbb R^{n\times n}$: all the vector fields below vanish at $\Psi=0$, and the rank condition fails at every singular matrix.
\end{remark}

For our specific bilinear control system \eqref{systchow}, we define as the state space the manifold $M$ that is the Lie group of non-singular matrices
\[
M=\{\Psi\in \mathbb R^{n\times n}| \det(\Psi)\neq 0 \} .
\]

On this $n^2$-dimensional manifold $M = \text{GL}(n)$ we define \say{elementary} vector fields given by
$$X^{i,j}(\Psi)=E_{i,j}\Psi, \Psi\in M, (i,j)\in \alpha$$  Thus, the Lie algebra generated by vector fields $X^{i,j}$ at a given matrix $\Psi$ is defined as
\begin{equation*}
    \operatorname{Lie}\left\{X^{1,1}, X^{1,2}, \ldots, X^{n-1,n}, X^{n,1}\right\}(\Psi) = \left\{X(\Psi) \mid X \in \operatorname{Lie}\left\{X^{1,1}, X^{1,2}, \ldots, X^{n-1,n}, X^{n,1}\right\}\right\},
\end{equation*}
and the Lie bracket generating condition that we will later verify and use is given by  \begin{equation}\label{Lie_condition}
    \dim\{\operatorname{Lie}\left\{X^{1,1}, X^{1,2}, \ldots, X^{n-1,n}, X^{n,1}\right\}(\Psi)\}=n^2 \quad \forall \Psi \in M.
\end{equation}

Now, we state and prove the theorem on the convergence of a linear system corresponding to a cyclic graph with a self-rooted vertex.

\begin{theorem}\label{theo:StabCirc}
     Let the graph $G$ be a cyclic graph with at least one vertex that is self-rooted.  Then, there exist measurable controls $u_j(t), t\in [0, \infty), j = 0, ..., n $ such that the fundamental matrix $\Psi(t)$ of system \eqref{systchow} converges exponentially  to zero as $t\rightarrow \infty$.

\end{theorem}

\begin{remark}
Note that without a self-rooted node there is no hope for asymptotic stability as then the trace of any corresponding matrix vanishes and by the Liouville theorem the phase volume is preserved.
\end{remark}
\begin{proof}

First we observe that without loss of generality, we can let $G$ be the graph associated with
\[
\alpha=\{(1,1),(1,2),(2,3),(3,4),\ldots,(k,k+1),\ldots,(n-1,n),(n,1)\} \, .
\]

Next, we apply the Chow--Rashevsky theorem to the system \eqref{systchow} on the open set $M=\mathrm{GL}(n)\subset\mathbb R^{n\times n}$ (see Remark~\ref{rem:ChowManifold}). Suppose the condition \eqref{Lie_condition} holds; this is verified below. Then the reachable set $R(1,I)$ is a neighborhood of $I$. In particular, it contains $\Phi_1=(1-\varepsilon)I$ for some small $\varepsilon>0$, and $\|\Phi_1\|=1-\varepsilon<1$. Hence there exist controls $u_0(t),u_1(t),\ldots,u_n(t)$ on $[0,1]$ such that the solution satisfies $\Psi(0)=I$ and $\Psi(1)=\Phi_1$. Note that only this local statement is needed. Then we can extend  the controls periodically in time and by Floquet theory we will have $\Psi(m) = \Psi(1)^m =\Phi_1^m \rightarrow 0 .$

 The system \eqref{syst_FundamentalMatrix} (or equivalently \eqref{systchow} ) is called right-invariant since it is preserved by multiplication from the right by any constant matrix with non-zero determinant. It is
known that the Lie bracket of right-invariant vector fields is right-invariant (Remark 18.4 in \cite{LieBrackets}), i.e., the commutator of two vector fields and the commutator of two matrices for the right-invariant system $\dot Y =AY$ are related in the following way
\begin{equation*}
    [AY,BY]=-[A,B]Y,
\end{equation*}
where $AY$ and $BY$ are vector fields; $Y\in M = \text{GL}(n),
 A \in\text{gl}(n)$,
 the space of all real $n \times n$ matrices. In other words, there is an isomorphism between the Lie algebra of such vector fields and the Lie algebra of matrices.
Therefore, to show that the Lie algebra bracket generating  condition holds, it is sufficient to investigate the corresponding algebra of matrices which we do next.

Now, we only need to prove that we can obtain any matrix by taking a sequence of linear combinations and  commutators of $E_{11}, E_{1,2}, E_{2,3},\ldots, E_{n,1}$. First, we observe that  for any two matrices $E_{i,j}$ and $E_{k,l}$, corresponding to  \say{elementary} vector fields, we obtain
\begin{equation}\label{commutator2}
\begin{split}
    [E_{i,j},E_{k,l}]&=E_{i,j}E_{k,l}-E_{k,l}E_{i,j}
    =\delta_{j,k}E_{i,l}-\delta_{l,i}E_{k,j}.
\end{split}
\end{equation}
By combining the elementary matrices, many new ones can be generated, when $j\neq k, l=i$ or $j=k, l\neq i$.

There is a special case when $j=k, i=l$ as then the commutator is a matrix with two nonzero elements at $(i,i)$ and $(k,k)$ which add up to zero.

Now we describe the procedure of obtaining an arbitrary matrix.
First, using  only the matrices from $\Sigma_\alpha$ with nonzero entry at a single element on the 2nd diagonal,
we generate  new matrices with one nonzero element on the third diagonal, i.e.,
$$E_{13}, E_{24},\ldots, E_{n-2,n}, E_{n-1,1}, E_{n,2}.$$ Taking commutators of these matrices with matrices from $\Sigma_\alpha$, we obtain matrices with one non-zero element on the fourth diagonal. Continuing this process of taking more and more commutators produces all matrices $E_{i,j}$ except when $i=j\ge 2$. Matrices of that form are obtained by taking the following  linear combination of $E_{1,1}$ and of the commutator  $[E_{1j},E_{j1}]$ for all $j\in \overline{2,n}$
\begin{equation}
\begin{split}
    E_{1,1}- [E_{1,j},E_{j,1}]&=
    E_{1,1}-E_{1,j}E_{j,1}+E_{j,1}E_{1,j}\\&=E_{1,1}-E_{1,1}+E_{j,j}\\&=E_{j,j}.
\end{split}
\end{equation}
Note that the presence of $E_{1,1}$ was essential in the last step of producing diagonal entries $E_{j,j}, j\geq 2$.
Therefore, we have proved that the Lie algebra of matrices over $\Sigma_\alpha$ generates the whole matrix space $\mathbb R^{n\times n}$.

 Returning back to the vector fields on $M$, we then obtain  that at any non-singular matrix $\Psi$ we can generate any vector field $C$ so that $X(\Psi)=B\Psi=C$. Since $\det\Psi \ne 0$, for any matrix $C$ we can find $B$, i.e., the Lie bracket generating condition assures that we can span  the full tangent space $\mathbb R^{n\times n}$.

Alternatively, one can use the global version of the theorem. To construct the fundamental matrix, we use the obtained controllability result and proceed in the following way. We will argue that  the system can be steered from any matrix with positive determinant to any other matrix with positive determinant, as we will not have to cross the set of singular matrices; in particular, we can choose these matrices as $I$ and $\frac{1}{2} I$. Since the system \eqref{systchow} is controllable, there should  exist a control $u(t)$ that can steer from $\Psi(0)=I$ to $\Psi(T)=\frac{1}{2}I$, where we obviously have $\|\Psi(T)\|<1$. For the corresponding  periodic system $A(t+T)=A(t)$, we get $x(mT)=(\Psi (T))^m x_0=(\frac{1}{2}I)^m x_0 \rightarrow 0$ as $m\rightarrow \infty$ for any $x_0$.

 We now justify the above claim and  give a complete proof that there is a control law which produces a path from $I$ to $\frac{1}{2} I$ in a subset of matrices with positive determinant.

To this end, let $\|\cdot\|$ be the operator norm and consider the ball of matrices $\Omega=\{I+D \,:\, \|D\|<1\}$. It is open and convex, hence connected, and it contains both $I$ and $\frac12 I=I+(-\frac12 I)$. Every matrix $I+D\in\Omega$ is invertible, since the Neumann series $\sum_{m=0}^{\infty}(-D)^m$ converges and is its inverse. Hence the determinant function does not vanish on $\Omega$. Since $\Omega$ is connected and $\det I=1$, every matrix in $\Omega$ has positive determinant. Thus $\Omega$ is a connected open subset of $\mathrm{GL}(n)$ on which \eqref{Lie_condition} holds at every point. By the manifold version of the Chow--Rashevsky theorem (Remark~\ref{rem:ChowManifold}) applied on $\Omega$, there is a control steering $I$ to $\frac12 I$ along a trajectory that stays in $\Omega$. (Equivalently, one can apply Remark~\ref{rem:ChowManifold} on the connected component $\mathrm{GL}^+(n)=\{\det>0\}$.)
\end{proof}

Now that we have  proved the theorem on the possibility of asymptotic stability in the special case of the cyclic graph, we establish the general result that asymptotically stable system can be designed if every node belongs to a strongly connected component with at least one self-loop.

First, we introduce the following lemma that will be used in the proof of the next theorem.
\begin{lemma}\label{PathA_il}
    Let $\alpha \subset \lbrace 1, \ldots, n \rbrace \times \lbrace 1,\ldots, n \rbrace$. If there is a directed path between two different nodes $v_i$ and $v_l$ of a graph $G$ associated with $\alpha$, then $E_{il}$ is in the Lie algebra generated by $\Sigma_\alpha$, i.e.  $E_{il}\in \mathcal{L} (\Sigma_\alpha)$.
\end{lemma}

\begin{proof}

Removing closed sub-walks if necessary, we may assume that the path is simple, i.e.\ it passes through pairwise distinct vertices $v_i=w_0,w_1,\ldots,w_r,w_{r+1}=v_l$ in this order, with $(w_s,w_{s+1})\in\alpha$. Since $w_{s+1}\neq w_0$, formula \eqref{commutator2} gives $[E_{w_0w_s},E_{w_sw_{s+1}}]=E_{w_0w_{s+1}}$ for $s=1,\ldots,r$, and by induction
    \begin{equation}
    [[\ldots[[E_{w_0w_1},E_{w_1w_2}],E_{w_2w_3}],\ldots],E_{w_rw_{r+1}}]=E_{w_0w_{r+1}}=E_{il}.
    \end{equation}
Therefore, $E_{il}\in \mathcal{L} (\Sigma_{\alpha})$.
\end{proof}

\begin{corollary}\label{CorPathA_il}
    A system associated with a strongly connected graph and with  at least one self-rooted node can be made asymptotically  stable.
\end{corollary}
\begin{proof}
    Since in a strongly connected graph every two vertices are connected by a path, Lemma \ref{PathA_il} implies that $E_{il}\in \mathcal{L} (\Sigma_{\alpha})$ for every pair $i,l$,  $i\neq l$, where $i,l=\overline{1,n}$. Hence, the Lie algebra over a strongly connected graph generates the whole matrix space $\mathbb R^{n\times n}$, except possibly the diagonal.
    Next, using the argument from the proof of the previous theorem we can also generate all diagonal elements. The rest of the cycle theorem's proof  applies word for word.
\end{proof}

 We introduce the following lemma that will be used to prove that the strong connectivity condition  is the necessary one.

\begin{lemma}\label{product_of_r}

Let the vertex $v_i$ belong to the graph associated with  $\Sigma_\alpha $ and suppose that $v_i$ does not belong to a strongly connected component, i.e. there is no directed path from $v_i$ to itself. Then,  any finite product of $r$ matrices from $\Sigma_\alpha$ has zero in $(i,i)$ entry.

\end{lemma}
\begin{proof}

Without loss of generality, we assume that the first node $v_1$ does not belong to a SCC. Then, we want to prove that a product of $r$ matrices from the SMS $\Sigma_\alpha$ has zero in $(1,1)$ entry. Let matrices $K_q \in \Sigma_\alpha, q=\overline{1,r}$ be given in the form
    \[K_q
      =
     \begin{bmatrix}
         k^{(q)}_{11} & k^{(q)}_{12} & \cdots & k^{(q)}_{1n}\\
         k^{(q)}_{21} & k^{(q)}_{22} & \cdots & k^{(q)}_{2n}\\
         \vdots & \vdots & \ddots & \vdots\\
         k^{(q)}_{n1} & k^{(q)}_{n2} & \cdots & k^{(q)}_{nn}
     \end{bmatrix} \]
     The $(1,1)$ entry of the product of $r$ matrices from $\Sigma_\alpha$ is given by
\begin{equation}\label{Prod_K_(1,1)}
    [K_r K_{r-1}\ldots K_3 K_2 K_1]_{11} = \sum_{i_{r-1}=1}^n \sum_{i_{r-2}=1}^n \ldots \sum_{i_{3}=1}^n \sum_{i_{2}=1}^n \sum_{i_{1}=1}^n
    k^{(r)}_{1 i_{r-1}}  k^{(r-1)}_{i_{r-1} i_{r-2}}
    \ldots
    k^{(3)}_{i_{3} i_{2}} k^{(2)}_{i_{2} i_{1}} k^{(1)}_{i_{1} 1}.
\end{equation}
If in the sum above there is a nonzero term, i.e., $$\exists \,i_{r-1}, i_{r-2}, \cdots, i_{3}, i_{2}, i_{1} \in \{1,\cdots,n\}:  k^{(r)}_{1 i_{r-1}}  k^{(r-1)}_{i_{r-1} i_{r-2}}
  \cdots
  k^{(3)}_{i_{3} i_{2}} k^{(2)}_{i_{2} i_{1}} k^{(1)}_{i_{1} 1} \ne 0,$$ 
then $v_1\to v_{i_{r-1}}\to v_{i_{r-2}}\to\cdots\to v_{i_1}\to v_1$ is a closed walk of length $r$ through $v_1$. Any closed walk through $v_1$ contains a directed cycle through $v_1$, which contradicts our assumption that $v_1$ does not belong to an SCC.  Therefore, the $(1,1)$ entry in the product is zero.
\end{proof}
 Formula \eqref{Prod_K_(1,1)} can be explained using the language of graph theory. We can interpret it as calculating the total weight of all possible closed walks of length $r$ through a sequence of directed graphs corresponding to matrices in the product, where $k^{(q)}_{ij}$ is the weight of the edge that starts at vertex $i$ and ends at vertex $j$ in the graph associated with matrix $K_q$. The nested summation $\left(\sum_{i_{r-1}=1}^n \ldots \sum_{i_{1}=1}^n\right)$ accounts for every possible intermediate vertex combination that travels from vertex $1$ through $r$ edges and returns to vertex $1$.
We now formulate and prove the main theorem in this section.

\begin{theorem}\label{Thm-switched-SCCw1loop}
    
    Let $\Sigma_\alpha$ be an SMS with associated graph $G$. There exists a locally integrable $A(t)\in\Sigma_\alpha$ for which the equilibrium $x=0$ of \eqref{systA(t)} is asymptotically stable if and only if every vertex of $G$ belongs to an SCC containing at least one self-loop. Moreover, when this condition holds, $A(t)$ can be chosen periodic and piecewise constant. When it fails, no choice of $A(t)\in\Sigma_\alpha$, periodic or not, makes $x=0$ asymptotically stable.

\end{theorem}

\begin{remark}
 Stabilizing controls can be chosen to be restricted to being piecewise constant and even with additional restriction of only one control acting at a time. This is a consequence of the density of piecewise constant controls in the space of all measurable controls; see \cite{IntroMathControl}, and the Appendix.
\end{remark}

\begin{proof}
Firstly, we start by  partitioning the graph into SCCs. It is well known that  any directed graph can be decomposed into SCCs and those nodes that do not belong to any SCC \cite{Topological-sort}. We can obtain a condensation \cite{CondensationSCCs} of the graph $G$, i.e., each SCC is represented by $B_i$ which also denotes a matrix associated with that SCC.  Vertices $B
_i$ and $B_j$ are connected with a directed edge if their SCCs are connected. The nodes which do not belong to any SCC are also denoted by $B_i$. The condensation of a graph $G$ is an acyclic graph. One can prove that the indices in the condensation graph can be rearranged so that if $B_i$ is connected to $B_j$, then $i<j$ and all vertices in $B_i$ have lower indices than vertices in $B_j$ (see topological sorting \cite{Topological-sort}). Once the condensation of the graph $G$ is obtained, any matrix $A\in \Sigma_\alpha$ takes the form:
\begin{equation}\label{A(t)condensation}
A(t)=
\begin{bmatrix}
    B_1 & C_{12} & C_{13} & ... & C_{1l} \\
   0 & B_2 & C_{23} & ... & C_{2l} \\
 0 & 0 & B_3 & ... & C_{3l} \\
  \vdots & \vdots &\vdots & \vdots & \vdots\\
 0 & 0 & 0 & ... & B_l \\
\end{bmatrix},
\end{equation}
where the matrices $C_{ij}$ incorporate the connections between SCCs $B_i$ and $B_j$. Thus, after condensation and rearrangement of indices, matrices from an SMS $\Sigma_\alpha$ become upper triangular block matrices.

In \eqref{A(t)condensation}, we set all free variables in matrices $C_{ij}$ to zero so that  
\[
A(t)=\operatorname{diag}(B_1(t),\ldots,B_l(t)) .
\]
Thus, the system is decomposed into $l$ independent systems
\begin{equation}
    \dot \Psi_i=B_i(t) \Psi_i,\quad i=\overline{1,l},
\end{equation}
each of which can be made asymptotically stable by Corollary \ref{CorPathA_il}. By the proof of Theorem~\ref{theo:StabCirc}, for each $i$ there is a control steering $\Psi_i$ from $I$ to $\frac12 I$ in some time $T_i$. 
Then $\Psi(T)=\operatorname{diag}(\Psi_1(T),\ldots,\Psi_l(T))=\frac12 I$, and extending $A(t)$ $T$-periodically gives asymptotic stability. Therefore, the original system \eqref{syst_FundamentalMatrix} has an asymptotically stable fundamental matrix as the solution matrix  for the corresponding  choice of $A(t)\in \Sigma_{\alpha}$, where the coefficients are measurable functions in $t$.

Next, using results on the density of piecewise constant controls in \cite{IntroMathControl}, see the appendix, we prove that an asymptotically  stable fundamental matrix can be obtained by piecewise constant control, in particular the one where only single $u_j(t)\neq 0$ at a given time. Indeed, by Theorem \ref{theo:341} in the appendix, the trajectories corresponding to piecewise constant controls are dense in the space of all trajectories. Hypothesis $(H)$, see the appendix, is satisfied since we can choose an arbitrarily small ball containing the origin when applying the Chow-Rashevsky theorem in the proof of Theorem \ref{theo:StabCirc}.  Therefore, by taking a sequence of piecewise constant controls converging to the given one, we can obtain an asymptotically stable fundamental matrix $\Psi(T)$.

Now, using Theorem \ref{Thm3.4.2fromIntroMathControl} from the appendix, we prove that we can restrict the controls to act one at a time.

   We define
   \begin{equation}\label{U'def}
       \mathbf{U}'=\left\{u^{(i)}\in\mathbb R^q \:\middle|\:
   [u^{(i)}]_j=
   \begin{cases}
       \pm 1, \text{ if } j=i,\\
       0, \text{ if } j\ne i,
   \end{cases} \text{ for } \forall i, j=\overline{1,q}\right\}.
   \end{equation}
Here $q=|\alpha|$ is the number of controls. We further define the set $\mathbf{U}\subset \mathbb R^q$ as a cross-polytope whose vertices have one coordinate equal to $\pm 1$ and all others are zeros. It is easy to see that $\mathbf{U'} \subset \mathbf{U}$ and
$\overline{co}(\mathbf{U'})=\mathbf{U}$. This set also contains the neighborhood of the origin and thus is an admissible control set for Chow-Rashevsky theorem.

   Since the control system \eqref{systchow} is linear with respect to the controls $u\in\mathbf{U}'\subset\mathbb R^q$, we find that $\mathbf{U}\subset\operatorname{\overline{co}}(\mathbf{U}')$ implies $F(t,x)\subset \overline{co}(F'(t,x))$, where $F(t,x)=\{f(t,x,u) | u\in\mathbf{U}\}$ and $F'(t,x)=\{f(t,x,u) \mid u\in\mathbf{U}'\}$.  Therefore, by Theorem \ref{Thm3.4.2fromIntroMathControl}, all trajectories of system \eqref{systchow} with measurable controls can be approximated by the trajectories of system \eqref{systchow} with controls taking values in the set $\mathbf{U}'$ of \eqref{U'def}. Since $\mathbf{U}'$ is finite, hence compact, Theorem~\ref{theo:341} applied to $\mathbf{U}'$ shows that these can in turn be approximated by piecewise constant controls with values in $\mathbf{U}'$, i.e.\ with only one control acting at a time.
This ends the proof of the first part of the theorem.

\vspace{2ex}

Now, we prove the converse, that if $G$ has a node that does not belong to any SCC, then the corresponding system is not asymptotically  stable. We start with establishing the lack of asymptotic  stability for piecewise constant control and then extend it to the general case of all admissible controls.

For $K_i\in \Sigma_\alpha$, $i=\overline{1,r}$, $r\in \mathbb{N}$, we will show that the product $e^{K_r}\ldots e^{K_2}e^{K_1}$ is not an asymptotically  stable matrix using Taylor expansion of the exponents. The product has the following form
    \begin{equation}\label{product_of_exp}
    \begin{gathered}
        P=e^{K_r}\ldots e^{K_2}e^{K_1}=\sum_{m=0}^{\infty} \frac{{K_r}^m}{m!} \ldots
 \sum_{m=0}^{\infty} \frac{{K_2}^m}{m!}\cdot \sum_{m=0}^{\infty} \frac{{K_1}^m}{m!} = \\
        =(I+K_r+K_r^2/2+\ldots)\ldots
        (I+K_2+K_2^2/2+\ldots)(I+K_1+K_1^2/2+\ldots) = \\=I+\text{ sum of different products of matrices $K_r, \ldots, K_2, K_1$.}
    \end{gathered}
    \end{equation}

Let $v_i$ be a vertex that does not belong to an SCC. By Lemma~\ref{product_of_r}, every product of the matrices $K_r,\ldots,K_1$ has zero $(i,i)$ entry, hence $P_{ii}=1$. If the controls are extended periodically with period $T$, then $\Psi(kT)=P^k$ is again a product of exponentials of matrices from $\Sigma_\alpha$, so $(P^k)_{ii}=1$ for all $k$. For $x=e_i$, the $i$-th component of $P^kx$ therefore equals $1$ for all $k$, so $P^kx\not\to 0$. This implies that the equilibrium is not asymptotically stable in the case of piecewise constant controls. 
For a general locally integrable, possibly unbounded, $A(t)\in\Sigma_\alpha$, the density theorems of Appendix~B do not apply directly, because they require a compact set of control values. Instead, we use the Peano--Baker series
\[
\Psi(t)=I+\int_0^t A(s_1)\,ds_1+\int_0^t\!\!\int_0^{s_1} A(s_1)A(s_2)\,ds_2\,ds_1+\int_0^t\!\!\int_0^{s_1}\!\!\int_0^{s_2} A(s_1)A(s_2)A(s_3)\,ds_3\,ds_2\,ds_1+\cdots,
\]
which converges uniformly on compact intervals for locally integrable $A$. Let $v_i$ be a vertex that does not belong to an SCC. Every term except $I$ is an integral of products of matrices from $\Sigma_\alpha$, and by Lemma~\ref{product_of_r} each such product has zero $(i,i)$ entry. Hence $\Psi_{ii}(t)=1$ for all $t\geq 0$. The solution with $x(0)=e_i$ therefore satisfies $x_i(t)=1$ for all $t$, so it does not converge to zero. This argument covers all admissible $A(t)$, including the piecewise constant ones treated above.

Finally, we prove that asymptotic stability is not possible if $G$ has an SCC without any self-loops. Let $B_j$ be the corresponding diagonal block in \eqref{A(t)condensation}, so that $\operatorname{tr}B_j(t)=0$ for all $t$. Write $x=(x_1,\ldots,x_l)$ according to the block structure. Because $A(t)$ is block upper triangular, the components $(x_{j+1},\ldots,x_l)$ satisfy a homogeneous linear system that does not involve $x_1,\ldots,x_j$. Choose initial data with $x_k(0)=0$ for all $k>j$. By uniqueness, $x_k(t)\equiv 0$ for $k>j$, and therefore
\[
\dot x_j=B_j(t)x_j .
\]
Let $\Phi_j(t)$ be the fundamental matrix of this subsystem. By Liouville's formula, $\det\Phi_j(t)=\exp\big(\int_0^t\operatorname{tr}B_j(s)\,ds\big)=1$ for all $t$, so $\Phi_j(t)\not\to 0$ as $t\to\infty$. Since the columns of $\Phi_j(t)$ are solutions, some initial condition $x_j(0)$ gives a solution with $x_j(t)\not\to 0$. Hence $x=0$ is not asymptotically stable.
\end{proof}

\vspace{2ex}

 \section{Discussion}

We considered linear dynamical systems (both discrete and continuous ones) with restricted connectivity and  with time-dependent coefficients. We have found the optimal conditions when the connectivity allows for convergence to the equilibrium for some choice of the one-parameter family of matrices from a given connectivity class.

\appendix

\section{Relation between discrete and continuous systems}

In this section we demonstrate that in the stationary case, the discrete and continuous systems are equivalent from the point of view of asymptotic stability, i.e.\ the existence of a Hurwitz, respectively Schur stable, matrix. Mortality with a single matrix, i.e.\ nilpotency of $I+A$, is a different question and is not considered here.

We also define stability of SMS for discrete and continuous systems.
\begin{definition}
  A matrix is Hurwitz if all its eigenvalues have negative real parts. A sparse matrix space $\Sigma_\alpha$ is called Hurwitz stable if the set $\{A | A \in \Sigma_\alpha\}$ contains a Hurwitz stable matrix, and unstable otherwise.
\end{definition}
\begin{definition}
    A matrix is Schur stable if all its eigenvalues are inside the unit circle in $\mathbb{C}$. A sparse matrix space $\Sigma_\alpha$ is called Schur stable if the set $\{I+ A \mid A \in \Sigma_\alpha\}$ contains a Schur stable matrix, and unstable otherwise.
\end{definition}
We consider discrete
\[
x \rightarrow x+ Ax,
\]
and continuous systems
\[
\dot x = Ax.
\]

The same question is raised for both systems: under what restrictions on $A$ the convergence of all solutions to zero is possible. It turns out that these two problems are equivalent in a certain sense.

It is well-known that the stability of a linear switching system is equivalent to the stability of its Euler discretization with a sufficiently small parameter $\epsilon>0$ \cite{Brayton}. In the following proposition, we use a similar idea to establish the equivalence between the stability of discrete and continuous linear with restricted connectivity.

\begin{proposition}
Sparse matrix space (SMS) $\Sigma_\alpha$ is Hurwitz stable if and only if SMS $\Sigma_\alpha$ is Schur stable.
\end{proposition}
\begin{proof}
The proof is based on the relation between the eigenvalues of matrices $A\in \mathbb R^{n\times n}$ and $I+\epsilon A$  $$\lambda_{I+\epsilon A}=1+\epsilon \lambda_A,$$
where $\epsilon>0$.
Note that $\Sigma_\alpha$ is closed under multiplication by scalars, so $\epsilon A\in\Sigma_\alpha$ whenever $A\in\Sigma_\alpha$.
Suppose $I+A$ is Schur stable for some $A\in\Sigma_\alpha$. Then $|1+\lambda|<1$ for every eigenvalue $\lambda$ of $A$, hence $\Re (\lambda)<0$, and $A$ is Hurwitz.
Conversely, let $A\in\Sigma_\alpha$ be Hurwitz. For each eigenvalue $\lambda$ of $A$,
\[
|1+\epsilon\lambda|^2=1+2\epsilon\Re(\lambda)+\epsilon^2|\lambda|^2<1
\quad\text{whenever}\quad 0<\epsilon<\frac{2|\Re(\lambda)|}{|\lambda|^2}.
\]
Choose $\epsilon$ smaller than the minimum of these bounds over the finitely many eigenvalues of $A$. Then $I+\epsilon A$, with $\epsilon A\in\Sigma_\alpha$, is Schur stable.
\end{proof}
\begin{corollary}
    If a graph $G$ has no self-rooted nodes, then the corresponding discrete system with a single time-independent matrix is not asymptotically stable.
\end{corollary}
Indeed, if the diagonal elements are zeros in $A$, then the sum of eigenvalues of $I+\epsilon A$  is equal to $n$. Hence, at least one eigenvalue has real part no less than 1 and hence  is not inside the unit circle.

For the next proposition we need to recall some definitions related to graph theory from \cite{SMS}. See \cite{SMS} for motivations and other references.

\begin{definition}
A {\em closed walk} of length $k\geq 1$ in a directed graph is a sequence of edges $(v_i,w_i)_{i=1}^k$ such that $w_i=v_{i+1}$ for $i=1,\ldots,k$, where $v_{k+1}=v_1$. A closed walk {\em visits} a vertex if it contains an edge incident to that vertex. A {\em cycle} is a closed walk for which $v_1,\ldots,v_k$ are pairwise distinct. \end{definition}

\begin{definition}
   A Hamiltonian cycle is a cycle that visits every vertex of the graph. 
\end{definition}
\begin{definition}
    A Hamiltonian decomposition of a graph $G$ is a decomposition into disjoint subgraphs $G_1,\ldots, G_k$ where each $G_i$ admits a Hamiltonian cycle.
\end{definition}

\begin{definition}
A Hamiltonian $k$-subgraph is a subgraph of $G$ of cardinality $k$ which admits a Hamiltonian decomposition.
\end{definition}

The next proposition is a direct analog of Theorem 2 in \cite{SMS} for the discrete system.

\begin{proposition}
    If the associated  graph for some $k \in [1,n]$ does not possess a Hamiltonian $k$-subgraph, then the discrete system is not asymptotically  stable.
\end{proposition}
\begin{proof}
Stability of discrete system $x\rightarrow x+Ax=(I+A)x$ is established by looking at its characteristic polynomial $\det (I+A-\lambda I)$.  In the proof of Theorem 2 in the paper \cite{SMS}, it is proved that
the absence of a Hamiltonian  $k$-subgraph implies that a coefficient of characteristic polynomial
\begin{align}
    \det (I+A-\lambda I)=\det (A-\underbrace{(\lambda-1)}_{\mu}I)=        \nonumber  \\
  (-1)^n ( \mu^n + c_{n-1} \mu^{n-1} +  \ldots + c_1 \mu + c_0 ) =0 \label{eqnmu}
\end{align}
is zero.
By \cite{Kaplan}, if one of the coefficients in characteristic polynomial is zero, then one of the eigenvalues will have a non-negative real part. Then, the following argument implies that the discrete system is not asymptotically stable as for some $\mu_j$ (a characteristic root in the polynomial in \eqref{eqnmu}), we have
    \begin{equation*}
    \Re(\mu_j)\ge 0
    \Leftrightarrow \Re (\lambda_j-1) \ge 0
    \Leftrightarrow \Re (\lambda_j) \ge 1
\end{equation*}
which implies that $\lambda_j$ is not inside the unit circle $|\lambda_j|\geq 1$.
\end{proof}

\section{\texorpdfstring{Theorems on density of trajectories \cite{IntroMathControl}}{Theorems on density of trajectories}}

We provide here two basic theorems on the density of solutions with  piecewise constant
control in the space of all measurable controls.

{\bf Hypothesis (H)} The set $\mathbf{U} \subset \mathbb{R}^m$ of control values is compact, $\mathcal D$ is an open subset of $\mathbb{R} \times \mathbb{R}^n$, the function $f: \mathcal D \times \mathbf{U} \to \mathbb{R}^n$ is continuous in all variables and continuously differentiable w.r.t. $x$.

\begin{theorem}[Theorem 3.4.1 in \cite{IntroMathControl}. Density of trajectories with piecewise constant controls]
\label{theo:341}

Consider the Cauchy problem
\begin{equation*}
    \dot x=f(t,x(t),u(t)), \quad x(0)=\bar{x},
\end{equation*}
where $u:[0,T]\rightarrow\mathbf{U}\subset \mathbb{R}^m$ is any measurable control, and let $f, \mathbf{U}$ satisfy the basic hypothesis $(H)$.
Then, the family of trajectories corresponding to piecewise constant controls is dense in the set of all solutions.
\end{theorem}

\vspace{2ex}

\begin{theorem}[Theorem 3.4.2 in \cite{IntroMathControl}. Approximation using a smaller set of controls]

\label{Thm3.4.2fromIntroMathControl}

    Let $f, \mathbf{U}$ satisfy the assumptions $(H)$. Consider a subset $\mathbf{U}^{\prime} \subset \mathbf{U}$ such that
$$
\overline{c o}\left\{f(t, x, u) ; \quad u \in \mathbf{U}^{\prime}\right\} \supseteq\{f(t, x, u) ; \quad u \in \mathbf{U}\} \quad \text { for all } t, x
$$

Then, every trajectory of
$$
\dot{x}=f(t, x, u), \quad x(0)=\bar{x}, \quad u(t) \in \mathbf{U}
$$
can be approximated by a trajectory of
$$
\dot{x}=f(t, x, u), \quad x(0)=\bar{x}, \quad u(t) \in \mathbf{U}^{\prime}
$$
uniformly on bounded intervals.
\end{theorem}

\section*{Acknowledgments}
This work was partially supported by the National Science Foundation under grants  NSF CMMI-2106043, NSF ECCS 24-26016.

The authors used AI assistance to  search the literature, improve proofs, check arguments, 
and edit the paper. The authors verified all mathematical statements and proofs and take full responsibility for the content.

\bibliographystyle{siamplain}
\bibliography{references}

@article {SMS,
    AUTHOR = {Belabbas, M.-A.},
     TITLE = {Sparse stable systems},
   JOURNAL = {Systems Control Lett.},
  FJOURNAL = {Systems \& Control Letters},
    VOLUME = {62},
      YEAR = {2013},
    NUMBER = {10},
     PAGES = {981--987},
      ISSN = {0167-6911,1872-7956},
   MRCLASS = {94C15 (05C45 93A14 93D05 94D99)},
  MRNUMBER = {3104264},
       DOI = {10.1016/j.sysconle.2013.07.004},
       URL = {https://doi.org/10.1016/j.sysconle.2013.07.004},
}

@book{Kaplan,
author = {Kaplan, Wilfred},
address = {Reading, Mass},
isbn = {0201036207},
language = {eng},
lccn = {62009401},
publisher = {Addison-Wesley Pub. Co.},
series = {Addison-Wesley series in mathematics},
title = {Operational methods for linear systems.},
year = {1962},
}

@article{CondensationSCCs,
author = {Greulich, Philip  and MacArthur, Ben D.  and Parigini, Cristina  and Sánchez-García, Rubén J. },
title = {Stability and steady state of complex cooperative systems: a diakoptic approach},
journal = {Royal Society Open Science},
volume = {6},
number = {12},
pages = {191090},
year = {2019},
doi = {10.1098/rsos.191090},

URL = {https://royalsocietypublishing.org/doi/abs/10.1098/rsos.191090},
eprint = {https://royalsocietypublishing.org/doi/pdf/10.1098/rsos.191090}
}

@book {Topological-sort,
    AUTHOR = {Cormen, Thomas H. and Leiserson, Charles E. and Rivest, Ronald
              L. and Stein, Clifford},
     TITLE = {Introduction to algorithms},
   EDITION = {Third},
 PUBLISHER = {MIT Press, Cambridge, MA},
      YEAR = {2009},
     PAGES = {xx+1292},
      ISBN = {978-0-262-03384-8},
   MRCLASS = {68-01 (05-01 05C85 68P05 68P10 68Q25 68Wxx)},
  MRNUMBER = {2572804},
}

@book{LieBrackets,
author = {Agrachev, Andrei A. and Sachkov, Yuri L.},
address = {Berlin ;},
booktitle = {Control theory from the geometric viewpoint},
isbn = {3540210199},
publisher = {Springer},
series = {Encyclopaedia of mathematical sciences ; v. 87. Control theory and optimization ; 2},
title = {Control theory from the geometric viewpoint },
year = {2004},
language = {eng},
lccn = {2008530153},
}

@article{biologylarge-scalesystems,
    author = {Soranzo, Nicola and Ramezani, Fahimeh and Iacono, Giovanni and Altafini, Claudio},
    title = "{Decompositions of large-scale biological systems based on dynamical properties}",
    journal = {Bioinformatics},
    volume = {28},
    number = {1},
    pages = {76-83},
    year = {2011},
    month = {11},
    issn = {1367-4803},
    doi = {10.1093/bioinformatics/btr620},
    url = {https://doi.org/10.1093/bioinformatics/btr620},
    eprint = {https://academic.oup.com/bioinformatics/article-pdf/28/1/76/50568277/bioinformatics\_28\_1\_76.pdf},
}

@article{GHARESIFARD-bilinear,
title = {Stabilization of bilinear sparse matrix control systems using periodic inputs},
journal = {Automatica},
volume = {77},
pages = {239-245},
year = {2017},
issn = {0005-1098},
doi = {https://doi.org/10.1016/j.automatica.2016.11.028},
url = {https://www.sciencedirect.com/science/article/pii/S0005109816304630},
author = {Bahman Gharesifard}
}

@book {IntroMathControl,
    AUTHOR = {Bressan, Alberto and Piccoli, Benedetto},
     TITLE = {Introduction to the mathematical theory of control},
    SERIES = {AIMS Series on Applied Mathematics},
    VOLUME = {2},
 PUBLISHER = {American Institute of Mathematical Sciences (AIMS),
              Springfield, MO},
      YEAR = {2007},
     PAGES = {xiv+312},
      ISBN = {978-1-60133-002-4; 1-60133-002-2},
   MRCLASS = {49-01 (49J15 49K15 93-01 93C15 93D15)},
  MRNUMBER = {2347697},
MRREVIEWER = {Jacek\ B.\ Krawczyk},
}

@ARTICLE{Brayton,
  author={Brayton, R. and Tong, C.},
  journal={IEEE Transactions on Circuits and Systems}, 
  title={Constructive stability and asymptotic stability of dynamical systems}, 
  year={1980},
  volume={27},
  number={11},
  pages={1121-1130},
  doi={10.1109/TCS.1980.1084749}}

@article{May1972,
  author  = {R. May},
  title   = {Will a large complex system be stable?},
  journal = {Nature},
  volume  = {238},
  year    = {1972},
  pages   = {413--414}
}

@incollection{Dahleh2011,
  author    = {M. Dahleh and M. Rinehart},
  title     = {Networked decision systems},
  booktitle = {The Impact of Control Technology},
  editor    = {T. Samad and A.M. Annaswamy},
  publisher = {IEEE Control Systems Society},
  year      = {2011}
}

@article{Rotkowitz2006,
  author  = {M. Rotkowitz and S. Lall},
  title   = {A characterization of convex problems in decentralized control},
  journal = {IEEE Transactions on Automatic Control},
  volume  = {51},
  number  = {2},
  year    = {2006},
  pages   = {274--286}
}

@article{Fax2004,
  author  = {J.A. Fax and R.M. Murray},
  title   = {Information flow and cooperative control of vehicle formations},
  journal = {IEEE Transactions on Automatic Control},
  volume  = {49},
  number  = {9},
  year    = {2004},
  pages   = {1465--1476}
}

@article{Jadbabaie2003,
  author  = {Ali Jadbabaie and Jie Lin and A. Stephen Morse},
  title   = {Coordination of groups of mobile autonomous agents using nearest neighbor rules},
  journal = {IEEE Transactions on Automatic Control},
  volume  = {48},
  number  = {6},
  year    = {2003},
  pages   = {988--1001}
}

@article{parigini2024homeostatic,
  title={Homeostatic regulation of renewing tissue cell populations via crowding control: stability, robustness and quasi-dedifferentiation},
  author={Parigini, Cristina and Greulich, Philip},
  journal={Journal of Mathematical Biology},
  volume={88},
  number={4},
  pages={47},
  year={2024},
  publisher={Springer}
}

@article{bliman2025feasibility,
  title={Feasibility and optimisation results for elimination by mass trapping in a metapopulation model},
  author={Bliman, Pierre-Alexandre and De la Tousche, Manon and Dumont, Yves},
  journal={Applied Mathematical Modelling},
  volume={144},
  pages={116047},
  year={2025},
  publisher={Elsevier}
}

@article{porter2016dynamical,
  title={Dynamical systems on networks},
  author={Porter, Mason A and Gleeson, James P},
  journal={Frontiers in Applied Dynamical Systems: Reviews and Tutorials},
  volume={4},
  pages={29},
  year={2016},
  publisher={Springer}
}

@article{deville2015modular,
  title={Modular dynamical systems on networks},
  author={DeVille, Lee and Lerman, Eugene},
  journal={Journal of the European Mathematical Society},
  volume={17},
  number={12},
  pages={2977--3013},
  year={2015}
}

@book{wu2007synchronization,
  title={Synchronization in complex networks of nonlinear dynamical systems},
  author={Wu, Chai Wah},
  year={2007},
  publisher={World scientific}
}

@article{antonelli2013interconnected,
  title={Interconnected dynamic systems: An overview on distributed control},
  author={Antonelli, Gianluca},
  journal={IEEE Control Systems Magazine},
  volume={33},
  number={1},
  pages={76--88},
  year={2013},
  publisher={IEEE}
}

@article{kassabov2021sufficiently,
  title={Sufficiently dense Kuramoto networks are globally synchronizing},
  author={Kassabov, Martin and Strogatz, Steven H and Townsend, Alex},
  journal={Chaos: An Interdisciplinary Journal of Nonlinear Science},
  volume={31},
  number={7},
  year={2021},
  publisher={AIP Publishing}
}

@Inbook{VoightTransvections,
author="Voight, John",
title="Strong approximation",
bookTitle="Quaternion Algebras",
year="2021",
publisher="Springer International Publishing",
address="Cham",
pages="477--502",
isbn="978-3-030-56694-4",
doi="10.1007/978-3-030-56694-4_28",
url="https://doi.org/10.1007/978-3-030-56694-4_28"
}

\end{document}